\documentclass[11pt,a4paper]{article}
\usepackage[T1]{fontenc}
\usepackage{lmodern}
\usepackage[left=28mm,right=28mm,top=25mm,bottom=27mm]{geometry}
\usepackage{mathtools,amssymb,amsthm}
\usepackage{booktabs,enumitem,microtype}
\usepackage[hidelinks]{hyperref}
\hypersetup{
  pdftitle={Critical groups and their generator numbers of token graphs},
  pdfauthor={Wenjun Xie and Yaoping Hou},
  pdfsubject={Algebraic graph theory},
  pdfkeywords={token graph, critical group, generator number, extremal graph}
}
\allowdisplaybreaks[1]
\numberwithin{equation}{section}
\newtheorem{theorem}{Theorem}
\newtheorem{lemma}[theorem]{Lemma}
\newtheorem{proposition}[theorem]{Proposition}
\newtheorem{corollary}[theorem]{Corollary}
\newcommand{\doi}[1]{\href{https://doi.org/#1}{\nolinkurl{doi:#1}}}
\newcommand{\arxiv}[1]{\href{https://arxiv.org/abs/#1}{\nolinkurl{arXiv:#1}}}

\title{\bfseries Critical groups and their generator numbers\\of token graphs}
\author{Wenjun Xie\thanks{\href{mailto:531865687@qq.com}{\nolinkurl{531865687@qq.com}}}
  \quad and \quad
  Yaoping Hou\thanks{Corresponding author. \href{mailto:yphou@hunnu.edu.cn}{\nolinkurl{yphou@hunnu.edu.cn}}}\\[5pt]
  \small College of Mathematics and Statistics, Hunan Normal University\\
  \small Changsha, Hunan 410081, China}
\date{}

\DeclareMathOperator{\rank}{rank}
\DeclareMathOperator{\nullity}{nullity}
\DeclareMathOperator{\im}{im}

\DeclareMathOperator{\tr}{tr}
\DeclareMathOperator{\adj}{adj}

\DeclareMathOperator{\Div}{Div}
\newcommand{\Q}{\mathbb Q}
\newcommand{\Z}{\mathbb Z}
\newcommand{\F}{\mathbb F}
\newcommand{\one}{\mathbf1}
\newcommand{\dd}{\mathrm d}

\begin{document}
\maketitle

\begin{abstract}
Let \(G\) be a connected graph on \(n\) vertices. We study the critical
group of its \(k\)-token graph \(F_k(G)\) and write \(\rho_k(G)\) for the
least number of generators of this group. Vertex--subset incidence induces
an embedding \(K(G)\to K(F_k(G))\). Its transpose induces a surjection
in the opposite direction, and their composite on \(K(G)\) is
multiplication by \(\binom{n-2}{k-1}\).
We bound \(\rho_k(G)\) at every token level. For even \(n\ge6\), the
complete graph uniquely attains the upper bound at every level. For odd
\(n\), it uniquely maximizes \(\rho_k\) when \(n\ge5h\), where
\(h=\min(k,n-k)\), but another graph exceeds it at infinitely many
middle levels. For two tokens and \(n\ge4\), the path attains the
minimum \(\lfloor(n-2)/2\rfloor\). Among trees, the star maximizes
\(\rho_k\) whenever \(h\) is even, \(h\le10\), or \(6n\ge25h-7\).
In particular, for five tokens it attains the tree maximum for every \(n\ge6\).
\par\smallskip\noindent\textit{Keywords.} Token graph, critical group, minimum number of generators, extremal graph.
\par\smallskip\noindent\textit{2020 Mathematics Subject Classification.} 05C25, 05C35, 05C50.
\end{abstract}

\section{Introduction}
Let \(G\) be a finite connected simple graph on \(n\ge2\) vertices.
A vertex of its \(k\)-token graph \(F_k(G)\) is a \(k\)-subset of
\(V(G)\), called a configuration. Two configurations are adjacent if
one is obtained from the other by moving a token along an edge of
\(G\) to an unoccupied vertex \cite{FFHHUW12}. Throughout, \(1\le k<n\).
We use \(n\) for the order of the base graph and \(N=\binom nk\) for the
order of the token graph. Complementing each configuration gives an
isomorphism \(F_k(G)\cong F_{n-k}(G)\). Thus either level in this pair
can be studied at its \emph{effective level} \(h=\min(k,n-k)\).

The critical group \(K(G)\) consists of the degree-zero integral
divisors on \(G\) modulo the image of its Laplacian. The matrix-tree
theorem gives \(|K(G)|=\tau(G)\), the number of spanning trees of
\(G\) \cite{BHN97,Big99,CP18}. For a finite abelian group \(A\), let
\(\dd(A)\) be the minimum size of a generating set, with \(\dd(0)=0\).
Our two questions are how \(K(G)\) embeds in \(K(F_k(G))\), and which
base graphs of a fixed order minimize or maximize
\[
 \rho_k(G)=\dd\bigl(K(F_k(G))\bigr).
\]
Write \(m(n,k)\) and \(M(n,k)\) for these extrema over connected graphs,
and \(M_{\rm tree}(n,k)\) for the maximum over trees. Complementation
gives \(\rho_k(G)=\rho_h(G)\) and the same equality for each extremum.
We identify extremizing base graphs up to isomorphism.

Let \(W_k\) be the vertex--subset incidence matrix with rows indexed
by configurations, columns by vertices and entry
\(W_k(S,v)=\mathbf1_{\{v\in S\}}\). Over the reals, this matrix explains
why the Laplacian spectrum of \(G\) is contained in that of \(F_k(G)\)
\cite{DDF21}. Over the integers it gives the two maps below.

\begin{theorem}[Integral transfer]\label{thm:transfer}
Let \(G\) be a connected simple graph on \(n\ge2\) vertices and \(1\le k<n\).
The matrices \(W_k\) and \(W_k^\top\) induce homomorphisms
\[K(G)\xrightarrow{\ \iota_k\ }K(F_k(G))\xrightarrow{\ \pi_k\ }K(G),\]
where \(\iota_k\) is injective, \(\pi_k\) is surjective, and
\begin{equation}\label{eq:map}
  \pi_k\iota_k=c_{n,k}\operatorname{id}_{K(G)},\qquad
 c_{n,k}=\binom{n-2}{k-1}.
\end{equation}
\end{theorem}

For every prime \(p\nmid c_{n,k}\), the embedded \(p\)-primary subgroup
of \(K(G)\) is a direct summand of the \(p\)-primary subgroup of
\(K(F_k(G))\) (Corollary~\ref{cor:split}). Since \(\pi_k\) is onto,
the image of any generating set of \(K(F_k(G))\) generates \(K(G)\).
A second lower bound comes from the token Laplacian over \(\F_2\).
For \(a=\lfloor n/2\rfloor\), \(r=\lfloor k/2\rfloor\), put
\[
 b(n,k)=
 \begin{cases}
 \binom{a-1}{r},& n\text{ even and }k\text{ odd},\\
 \binom{a}{r},&\text{otherwise}.
 \end{cases}
\]
\begin{theorem}[Bounds at every token level]\label{thm:general}
For every connected graph \(G\) of order \(n\) and \(1\le k<n\),
\begin{equation}\label{eq:general-upper}
 \max\{\dd(K(G)),\, b(n,k)-1\}\ \le\ \rho_k(G)\
 \le\ \binom nk-1-\binom{n-2}{k-1}.
\end{equation}
For even \(n\), \(K_n\) attains the upper bound. It is the unique
maximizer up to isomorphism for even \(n\ge6\).
\end{theorem}
For \(k=2\) and \(n\ge4\), the path \(P_n\) attains \(m(n,2)=b(n,2)-1\).
The complete graph \(K_n\) is the unique maximizer for \(n\ge6\)
(Theorem~\ref{thm:extrema}). The minimum already behaves differently
on eight vertices. One tree attains \(b(8,k)-1\) at both \(k=3\)
and \(k=4\), and the path requires more generators at both levels.
For odd \(n\), the complete graph is the unique maximizer when \(n\ge5h\)
(Section~\ref{sec:framework} for \(h=1\), Theorem~\ref{thm:stable}
for \(h\ge2\)). Theorem~\ref{levels:infinite-theorem} gives an infinite
family in which \(\rho_k(K_n)<M(n,k)\) at the two middle levels.

Let \(S_n=K_{1,n-1}\) be the star. The double star \(D_{a,b}\) is
obtained by adjoining \(a\) leaves to one endpoint of an edge and \(b\)
to the other, where \(a,b\ge1\) and \(a+b=n-2\).
\begin{theorem}[The star among trees]\label{thm:tree}
Let \(h=\min(k,n-k)\). If \(h\) is even, \(h\le10\), or \(6n\ge25h-7\),
then \(\rho_k(S_n)=M_{\rm tree}(n,k)\). At \(h=1\) all trees attain
this maximum. For \(h\ge2\) in the stated ranges, the following are
all the additional maximizing trees.
\begin{itemize}[nosep,label=\(\bullet\)]
\item For \((n,h)=(4,2)\), the path \(P_4\).
\item For the pairs in the table below, all \(D_{a,b}\) with both
\(a\) and \(b\) even.
\[
\begin{array}{c|cccc}
 h&3&5&7&9\\ \hline
 n&6&10,12&14,16,18&20
\end{array}
\]
\end{itemize}
For every odd \(h\ge5\), a tree \(T\) of diameter at least six
satisfies \(\rho_k(T)<\rho_k(S_n)\), with diameter measured in edges.
\end{theorem}
For five tokens this settles the tree maximum at every order \(n\ge6\).
At prime effective levels the proof also gives an explicit value in
the large-order range (Corollary~\ref{cor:prime-tree}).

Recent work on token graphs gives eigenvalue bounds \cite{Lew24,DFM25},
algebraic connectivity results \cite{DF24,SDFZ25}, and algebras
containing their Laplacians \cite{Reyes2026}. For complete base graphs,
integral decompositions are known for the line graph \(F_2(K_n)\)
\cite{BMMPR12} and for Johnson graph Laplacians \cite{Ducey2025}.
Our extremal arguments compare ranks of token Laplacians over prime
fields. One base edge gives a rank bound at every prime. A matching
between two disjoint vertex sets, or a path in a tree, can force
larger ranks and hence a smaller generator number.

\section{Embedding the base critical group}\label{sec:transfer}
For a graph \(G\), write \(A(G)\) for its adjacency matrix and \(L(G)\)
for its degree matrix minus \(A(G)\). Divisors are column vectors
indexed by vertices, and \(\one\) denotes the all-one vector of the
appropriate dimension. Thus
\[
 \Div^0(G)=\{a\in\Z^{V(G)}:\one^\top a=0\},\qquad
 K(G)=\Div^0(G)/L(G)\Z^{V(G)}.
\]
Write \(L_k(G)=L(F_k(G))\) for the full token Laplacian and suppress
\(G\) when the base graph is fixed. In particular \(L_1=L(G)\).
Connectedness of \(G\) implies connectedness of \(F_k(G)\)
\cite{FFHHUW12}. We use \(\binom ab=0\) for \(a\ge0\) and
\(b\notin\{0,\ldots,a\}\).

\begin{lemma}[\cite{DDF21}]\label{lem:intertwine}
The matrix \(W_k\) satisfies \(L_kW_k=W_kL_1\) and
\(W_k^\top L_k=L_1W_k^\top\). Its Gram matrix is
\[
 W_k^\top W_k=c_{n,k}I_n+\binom{n-2}{k-2}J_n,
 \qquad J_n=\one\one^\top .
\]
\end{lemma}
\begin{proof}
For a fixed \(v\), the \(v\)th column of \(W_k\) records the configurations
containing \(v\). Only moves along an edge incident to \(v\) change that
indicator. Summing these changes gives \(L_kW_k=W_kL(G)\) for every \(k\).
Transposition gives the other intertwining identity. In \(W_k^\top W_k\)
the diagonal counts \(k\)-sets containing one specified vertex and an
off-diagonal entry counts those containing two. Their difference is
\(\binom{n-2}{k-1}\), as claimed.
\end{proof}

\begin{proof}[Proof of Theorem~\ref{thm:transfer}]
The column sums of \(W_k\) are
\(\binom{n-1}{k-1}\) and its row sums are \(k\), so both \(W_k\) and
\(W_k^\top\) preserve degree zero. Lemma~\ref{lem:intertwine} shows
that both preserve the integral Laplacian images. Hence
\(\iota_k[a]=[W_ka]\) and \(\pi_k[D]=[W_k^\top D]\) are well defined.

For distinct vertices \(u,v\), choose a \((k-1)\)-set \(R\) avoiding them.
Such a set exists because \(k-1\le n-2\). Write \(e_I\) for the
coordinate vector indexed by \(I\) and put
\(d_{uv}=e_{R\cup\{u\}}-e_{R\cup\{v\}}\). Then
\(W_k^\top d_{uv}=e_u-e_v\). These vertex differences generate the
degree-zero lattice, proving surjectivity of \(\pi_k\).

For injectivity, take \(a\in\Div^0(G)\) and suppose \(W_ka=L_k z\) with
\(z\) integral. Since \(\ker_{\Q}L_1=\Q\one\) and \(L_1\) is symmetric,
its rational image is the degree-zero hyperplane. Choose \(x\in\Q^n\)
with \(a=L_1x\). Intertwining gives \(L_k(W_kx-z)=0\). Connectivity of
\(F_k(G)\) makes \(W_kx-z\) constant, so
\[
 x_u-x_v=d_{uv}^{\top}W_kx=d_{uv}^{\top}z\in\Z .
\]
Fix a vertex \(v_0\). Then \(y=x-x_{v_0}\one\) is integral and
\(a=L_1y\), which proves injectivity. Finally
\(J_na=0\) on degree-zero divisors, so the Gram identity gives
\(W_k^\top W_k a=c_{n,k}a\).
\end{proof}

\begin{corollary}\label{cor:split}
For a finite abelian group \(A\), let \(A[c]=\{a\in A:ca=0\}\) and
let \(A_{(p)}\) be the subgroup of elements of \(p\)-power order. With
\(c=c_{n,k}\), one has
\(\iota_k(K(G))\cap\ker\pi_k=\iota_k(K(G)[c])\).
For every prime \(p\nmid c\),
\[
 K(F_k(G))_{(p)}=\iota_k(K(G)_{(p)})\oplus(\ker\pi_k)_{(p)}.
\]
\end{corollary}
\begin{proof}
The composite formula gives the intersection. On \(K(G)_{(p)}\)
multiplication by \(c\) has an inverse whenever \(p\nmid c\). Composing
that inverse with \(\iota_k\) gives a section of \(\pi_k\) on this subgroup.
\end{proof}

The prime restriction in Corollary~\ref{cor:split} is necessary.
Take \(G=K_4\) and \(k=2\), so \(c_{4,2}=2\).
The reduced base Laplacian \(4I_3-J_3\) has Smith factors \(1,4,4\).
The line graph \(F_2(K_4)\) has critical group
\(\Z_2\oplus\Z_8\oplus\Z_{24}\), where \(\Z_j=\Z/j\Z\)
\cite[Corollary~9.1]{BMMPR12}. Its \(2\)-primary group has elementary
divisors \(2,8,8\), so the embedded \(\Z_4^2\) cannot be a direct summand.

\section{Bounds at every token level}\label{sec:framework}
For each prime \(p\), two ranks enter the argument. We write
\[
 r_{p,k}(G)=\dim_{\F_p}\bigl(K(F_k(G))/pK(F_k(G))\bigr),\qquad
 \ell_{p,k}(G)=\rank_{\F_p}L_k(G).
\]
The first is the \(p\)-rank of the finite group. To see its relation
to the matrix rank, delete one row and the corresponding column from
\(L_k(G)\). The resulting reduced Laplacian has cokernel \(K(F_k(G))\).
The full Laplacian has the same positive Smith factors and one extra
zero factor \cite{Big99,CP18}. Each positive factor divisible by \(p\)
contributes one to \(r_{p,k}(G)\), while the zero factor contributes
one further dimension to the kernel of the full matrix. A prime
dividing the first nonunit Smith factor divides all later factors.
If there are no nonunit factors, the group is trivial. Thus
\begin{equation}\label{eq:prime-rank}
 \begin{aligned}
 r_{p,k}(G)&=N-1-\ell_{p,k}(G),\\
 \rho_k(G)&=\max_p r_{p,k}(G)=N-1-\min_p\ell_{p,k}(G),
 \end{aligned}
\end{equation}
where the extrema are over all primes. In particular, a single prime
can witness a lower bound for \(\rho_k(G)\). An upper bound requires
control of \(\ell_{p,k}(G)\) at every prime.

\subsection{The lower bounds}
Surjectivity of \(\pi_k\) gives \(\rho_k(G)\ge\dd(K(G))\).
To bound the binary nullity, count the legal moves from \(S\).
Each edge with exactly one endpoint in \(S\) contributes one move, so
\begin{equation}\label{eq:degree}
 \deg_{F_k(G)}(S)=\sum_{v\in S}\deg_G(v)-2|E(G[S])|.
\end{equation}
For an endomorphism \(A\) of a vector space \(V\), let
\(\mathcal D_k(A)\) be the additive action on \(\bigwedge^k V\) defined by
\begin{equation}\label{eq:exterior-definition}
 \mathcal D_k(A)(v_1\wedge\cdots\wedge v_k)
 =\sum_{i=1}^k v_1\wedge\cdots\wedge Av_i\wedge\cdots\wedge v_k.
\end{equation}
Order the vertices and identify each \(k\)-subset with the wedge of
its coordinate vectors in increasing order. In this basis, over \(\F_2\),
\begin{equation}\label{eq:token-exterior}
 L_k(G)=\mathcal D_k(L(G)).
\end{equation}
Indeed, the correction term in \eqref{eq:degree} vanishes and the
signs from reordering exterior factors disappear. The surviving
off-diagonal terms are exactly the legal token moves.

\begin{lemma}\label{lem:parity}
If \(A\in M_n(\F_2)\) is symmetric and \(A\one=0\), then
\(\det(tI+A)=t^{n\bmod2}f(t)^2\) for some \(f\in\F_2[t]\).
\end{lemma}
\begin{proof}
Write \(g=\det(tI+A)\) and \(C=\adj(tI+A)\).
Symmetry gives \(\one^\top C\one=\tr C=g'\) in characteristic two.
Since \(tC\one=g\one\), we have \(tg'=ng\). Consequently only powers
of the same parity as \(n\) occur in \(g\), which gives the factorization.
\end{proof}
\begin{proposition}\label{prop:all-lower}
Over \(\F_2\), \(\dim\ker L_k(G)\ge b(n,k)\). Consequently every
connected base graph satisfies \(\rho_k(G)\ge b(n,k)-1\).
\end{proposition}

\begin{proof}
Let \(A=L(G)\) over \(E=\overline{\F}_2\), and take an upper triangular
form of \(A\). By Lemma~\ref{lem:parity}, all nonzero eigenvalues occur with
even algebraic multiplicity. Pair equal diagonal entries. In odd order
leave one zero unpaired. In even order at least one zero pair occurs,
since \(A\one=0\). Mark one such pair.

We first separate the pairs while retaining their multiplicities. To
the two diagonal entries of pair \(i\) add \(t\alpha_i\), where the
\(\alpha_i\in E\) are distinct and nonzero except on the
marked pair in even order, where \(\alpha_i=0\). Keep the unpaired zero in odd order fixed.
Keep every off-diagonal entry unchanged. The resulting triangular matrix
\(A(t)\) specializes to \(A\). Over \(E(t)\) its generalized eigenspaces
are two-dimensional, one for each pair, with an additional zero line in
odd order. Indeed, the perturbed eigenvalues of distinct pairs are
distinct rational functions, and the characteristic polynomial splits.
The entries of \(\mathcal D_k(A(t))\) are polynomials in \(t\).
Every minor nonzero at \(t=0\) is nonzero over \(E(t)\), so the nullity
at \(t=0\) is at least the nullity over \(E(t)\).

On the top exterior power of any two-dimensional generalized eigenspace
the additive action is multiplication by the trace, which is twice its
eigenvalue and hence zero. For \(k=2r\), wedging the top forms from
any \(r\) of the \(a=\lfloor n/2\rfloor\) pairs gives \(\binom ar\)
kernel vectors. They lie in distinct summands of the exterior power of
a direct sum and are independent. For \(k=2r+1\) and odd \(n\), wedge
the same products with a generator of the unpaired zero line.
For \(k=2r+1\) and even \(n\), instead use a nonzero kernel vector
in the marked zero pair and choose \(r\) of the other \(a-1\) pairs.
This gives \(\binom{a-1}{r}\) independent vectors. Specialize back to
\(A\) and use \eqref{eq:token-exterior}. This proves the nullity bound.
\end{proof}

\subsection{The upper bound and even-order equality}
Fix an edge \(uv\) of \(G\). Index rows by \(U\cup\{u\}\) and columns
by \(U\cup\{v\}\), over the \((k-1)\)-sets \(U\) avoiding \(u,v\).
The diagonal entries are \(-1\), and configurations off the diagonal
differ in at least four vertices. This submatrix therefore has rank
\(c_{n,k}\) at every prime. Equation~\eqref{eq:prime-rank} proves
the upper bound in \eqref{eq:general-upper}.

\begin{proposition}
\label{prop:binary-complete}
For \(1\le k\le n-1\),
\begin{equation}\label{eq:binary-complete}
 \ell_{2,k}(K_n)=
 \begin{cases}
 \binom{n-2}{k-1},&n\text{ even},\\
 \binom{n-1}{k-1},&n\text{ odd},\ k\text{ even},\\
 \binom{n-1}{k},&n\text{ odd},\ k\text{ odd}.
 \end{cases}
\end{equation}
\end{proposition}

\begin{proof}
Put \(e=\one\) and \(\phi(x)=\sum_i x_i\), so \(J=e\phi\).
For even \(n\), \(L(K_n)=J\) over \(\F_2\). In a basis consisting
of \(e\), a vector \(f\) with \(\phi(f)=1\), and a complement of
\(\langle e\rangle\) in \(\ker\phi\), the only nonzero action is
\(f\mapsto e\). In degree \(k\) the wedges containing \(f\) and
omitting \(e\) thus give exactly \(\binom{n-2}{k-1}\) independent
images. For odd \(n\), \(L(K_n)=I+J\) acts as zero on
\(\langle e\rangle\) and as the identity on the complementary
\(\ker\phi\). The wedges omitting or containing \(e\) have respective
eigenvalues \(k\) and \(k-1\) modulo two. Counting them proves the formula.
\end{proof}
For even \(n\), \(\ell_{2,k}(K_n)=c_{n,k}\), so \(K_n\) attains
the upper bound in \eqref{eq:general-upper}. For either parity of \(n\),
the case \(h=1\) reduces to \(F_1(G)=G\). At a prime dividing \(n\),
\(L(K_n)=nI-J\) has rank one. If another graph attains the same generator
number, its Laplacian must also have rank one at some prime.
Connectedness gives a nonzero off-diagonal entry in every row and column.
A rank-one matrix with no zero row or column has all entries nonzero,
so all vertex pairs are adjacent. Hence only \(K_n\) attains the maximum.
For a polynomial \(f\), write \([x^k]f\) for its coefficient of \(x^k\).

\begin{lemma}\label{lem:matching}
Suppose \(A=\{a_1,\ldots,a_m\}\) and \(B=\{b_1,\ldots,b_m\}\) are disjoint
and the bipartite graph of edges between them has a unique perfect matching.
For any \(m\ge1\) and any field \(\mathbb K\),
\begin{equation}\label{eq:matching}
 \rank_{\mathbb K} L_k(G)\ \ge\
 \frac{\binom nk-[x^k](1+x^2)^m(1+x)^{n-2m}}{2}.
\end{equation}
\end{lemma}
\begin{proof}
Index the pairs so that \(a_i b_i\) are the matching edges. Draw an arc
\(i\to j\) for each additional edge \(a_i b_j\). A directed circuit would
give a second perfect matching by reassigning its partners. Choose integers
\(s_i\) increasing along each arc. Give \(a_i,b_i\) weights \(D+s_i,-D+s_i\),
respectively, and the other vertices weight zero. For \(D\) sufficiently
large, the moves of largest weight increase are precisely \(b_i\to a_i\),
each with increase \(2D\).

Give a configuration \(S\) the sum \(w(S)\) of its vertex weights and put
\(Q=\operatorname{diag}(t^{w(S)})_S\). Over \(\mathbb K(t)\) the matrix
\(t^{2D}Q^{-1}L_k Q\) has the rank of \(L_k\). Its entries are polynomials
in \(t\). At zero only the selected moves survive, each with coefficient
\(-1\). A minor nonzero after evaluation is a nonzero polynomial, so it
suffices to bound the rank of this move operator.

Fix the configuration outside the pairs and the number of tokens on
each pair. If \(j\) pairs are singly occupied, index the block by the
subsets of \(\{1,\ldots,j\}\) recording which of these tokens occupy
their \(a\)-vertex. Up to a common sign the operator adds one index
in all possible ways. For \(j\ge1\), restricting columns to subsets
omitting index \(1\) and rows to subsets containing it gives an identity
matrix up to sign, of order \(2^{j-1}\). In characteristic two the
operator squares to zero, since two additions can be made in either
order. Thus its rank is exactly \(2^{j-1}\) in that characteristic.
Configurations with no singly occupied pair are counted by
\([x^k](1+x^2)^m(1+x)^{n-2m}\), giving \eqref{eq:matching}.

\end{proof}

\begin{lemma}\label{lem:two-pairs}
If \(G\) is a connected graph on \(n\ge4\) vertices and is neither a star
nor complete, then it contains disjoint two-element sets \(A,B\) whose
cross edges admit a unique perfect matching.
\end{lemma}
\begin{proof}
Fix an edge \(uv\). Outside its endpoints write \(a_y,b_y,c_{yz}\) for
the adjacency indicators of \(uy,vy,yz\). With rows \(u,y\) and columns
\(v,z\), for distinct \(y,z\), the determinant of the adjacency submatrix
is \(c_{yz}-a_zb_y\). If it is nonzero, exactly one matching occurs.
If all these determinants vanish, then \(c_{yz}=a_zb_y=a_yb_z\).
When \(a=b\), all common neighbors form a clique and all other vertices
outside \(u,v\) are isolated. Connectedness gives \(K_n\).
Otherwise exchange endpoints so that \(a_y=1,b_y=0\) for some \(y\).
The equalities give \(b_z=0\) for all \(z\), and all \(c_{yz}\) vanish
(for every pair of distinct outside vertices). Connectedness forces a
star with center \(u\).
\end{proof}
For a finite set \(X\) and \(1\le j\le |X|\), denote by \(U_j(X)\)
the inclusion matrix whose rows are \(j\)-subsets and whose columns
are \((j-1)\)-subsets of \(X\). Its \((S,R)\) entry is
\(\mathbf1_{\{R\subseteq S\}}\). The matrix \(W_k\) in
Theorem~\ref{thm:transfer} has single vertices as columns at every level.
\begin{proposition}\label{prop:noncomplete}
Let \(2\le k\le n/2\), and let \(G\) be a connected noncomplete graph
on \(n\) vertices. Over every field \(\mathbb K\),
\begin{equation}\label{eq:R}
 \rank_{\mathbb K}L_k(G)\ge R(n,k):=2\left\{\binom{n-4}{k-1}+
                              \binom{n-4}{k-2}+\binom{n-4}{k-3}\right\}.
\end{equation}
In particular, \(\rank_{\mathbb K}L_2(G)\ge 2n-6\) for \(n\ge4\).
\end{proposition}
\begin{proof}
For a nonstar, combine Lemmas~\ref{lem:matching} and~\ref{lem:two-pairs}
with \(\big((1+x)^4-(1+x^2)^2\big)/2=2x+2x^2+2x^3\).
For a star with leaf set \(X\), put \(U=U_k(X)\) and order the
configurations avoiding the center before those containing it. Then
\[
 L_k(S_n)=\begin{pmatrix}kI&-U\\-U^\top&(n-k)I\end{pmatrix}.
\]
Put \(c=c_{n,k}\). If \(k\) is invertible in \(\mathbb K\), the
first diagonal block has rank \(\binom{n-1}{k}=(n-1)c/k\).
Otherwise fix a leaf \(v\) and take the columns of \(U\) avoiding
\(v\) and the rows obtained by adjoining \(v\). This identity
submatrix gives an invertible block
\(\left(\begin{smallmatrix}0&-I_c\\-I_c&*\end{smallmatrix}\right)\)
of \(L_k(S_n)\). For \(n\ge2k+1\), both cases give at least
\(2c\ge R(n,k)\) by Pascal's identity. At \(n=2k\), direct expansion gives
\[
 \frac{R(2k,k)}{c}=1+\frac{k-2}{2k-3}
       \le\frac{2k-1}{k}\le2 ,
\]
so the same bound holds in both characteristics.
\end{proof}

\begin{proof}[Completion of the proof of Theorem~\ref{thm:general}]
It remains to prove uniqueness at even orders \(n\ge6\). By
complementation and the argument at level one we may take \(2\le k\le n/2\).
Put \(c=c_{n,k}\). Two applications of Pascal's identity give
\[
 R(n,k)-c=\binom{n-4}{k-1}+\binom{n-4}{k-3}>0,
\]
since \(1\le k-1\le n-4\). Proposition~\ref{prop:noncomplete} gives
\(\ell_{p,k}(G)>c\) at every prime for every noncomplete \(G\).
Hence \(\rho_k(G)<N-1-c=\rho_k(K_n)\).
\end{proof}

\section{The two-token extrema}\label{sec:rigidity}
Put \(\beta_n=\binom{n-1}{2}\). Besides \(K_n\), the graph
\(B_n=K_2\vee\overline{K_{n-2}}\) will occur at several levels.
It consists of an independent set of size \(n-2\) and two adjacent
vertices, each joined to the whole independent set.
\begin{theorem}\label{thm:extrema}
For \(n\ge4\), \(m(n,2)=\lfloor(n-2)/2\rfloor\), attained by \(P_n\).
The maximum is \(\beta_n\) for even \(n\) and \(\beta_n-1\) for odd \(n\).
For \(n\ge6\) only \(K_n\) attains it. The maximizers at orders four
and five are respectively \(K_{2,2},K_4-e,K_4\) and \(B_5,K_5\).
Every connected noncomplete graph of order \(n\ge6\) satisfies
\(\rho_2(G)\le\beta_n-(n-4)\).
\end{theorem}
\begin{proof}
Since \(b(n,2)=\lfloor n/2\rfloor\), Theorem~\ref{thm:general} gives
\(\rho_2(G)\ge\lfloor(n-2)/2\rfloor\). To obtain
generators for the path, place each configuration \(\{a,b\}\) with
\(a<b\) at \((a,b)\). Put \(m=n-2\). The unit squares with lower left
corners \((i,j+1)\) for \(1\le i<j\le m\) are bounded faces. There
are \(\binom m2=(n-1)(n-2)-\binom n2+1\) of them, which accounts for
all bounded faces by Euler's formula. Their edge adjacency is \(F_2(P_m)\).
Deleting the unbounded face from the dual Laplacian therefore gives
\(4I-A(F_2(P_m))\). Planar duality identifies its cokernel with
\(K(F_2(P_n))\) \cite[Proposition~8]{BHN97}.

Set \(T=A(P_m)-2I\) and \(e=e_1\). Path moves preserve the order
of distinct token positions and a collision gives a zero wedge,
so \(\mathcal D_2(T)=A(F_2(P_m))-4I\) over \(\Z\).
The vectors \(e,Te,\ldots,T^{m-1}e\) form an integral basis since
\(T^j e\) has last nonzero coordinate \(1\) in position \(j+1\).
In the cokernel the relation \([Tu\wedge v]=-[u\wedge Tv]\)
reduces each basis wedge to \(\pm[e\wedge T^j e]\).
Cayley--Hamilton reduces \(j\) to \(0\le j<m\), and for even \(j=2i\)
the class equals \((-1)^i[T^i e\wedge T^i e]=0\).
The \(\lfloor m/2\rfloor\) remaining classes prove the minimum.

For \(K_n\), two configurations are adjacent when the corresponding edges
of \(K_n\) share an endpoint. Thus \(F_2(K_n)\) is the line graph of \(K_n\).
Berget et al.\ determine its critical group
\cite[Corollary~9.1]{BMMPR12}. Their decomposition has \(\beta_n\)
nontrivial cyclic factors when \(n\) is even and \(\beta_n-1\) when \(n\)
is odd, for \(n\ge4\). All these factors have even order, so reduction
modulo two shows that their number is exactly \(\rho_2(K_n)\).

For \(G\not\cong K_n\), Proposition~\ref{prop:noncomplete} gives
\(\rho_2(G)\le\binom n2-1-(2n-6)=\beta_n-(n-4)\).
For \(n\ge6\) this is strictly below \(\rho_2(K_n)\) for either parity of \(n\).
At \(n=4,5\), generate connected graphs by adjoining a vertex with
nonempty neighborhood and identifying isomorphic outputs. A leaf of a
spanning tree can always be deleted, so the construction is exhaustive.
For each graph, reduce \(L_2\) modulo the prime divisors of a
principal cofactor, the only primes at which its rank can drop.
Of the six graphs of order four, the three listed have \(\rho_2=3\)
and the other three have \(\rho_2=1\). Among the 21 graphs of order
five, \(\ell_{p,2}(G)<5\) only for \((G,p)=(K_5,2),(B_5,5)\).
In both cases \(\ell_{p,2}(G)=4\).
\end{proof}

For \(k=3,4\), a single eight-vertex tree attains the universal lower
bound at both levels. Let \(T\) have three paths of lengths \(1,3,3\)
meeting at one endpoint, with edges \(01,02,23,34,05,56,67\). Then
\[
 \rho_3(T)=m(8,3)=2,\qquad \rho_4(T)=m(8,4)=5 .
\]
To see this, let \(\widetilde L_k\) be a reduced Laplacian of \(F_k(T)\),
and \(g_k\) the gcd of the entries of its adjugate. Exact elimination gives
\[
 (g_3,\nullity_{\F_2}\widetilde L_3)=(4,2),\qquad
 (g_4,\nullity_{\F_2}\widetilde L_4)=(16,5).
\]
The cofactors are the minors of order one less than the matrix size,
so \(g_k\) is the product of the Smith factors preceding the largest.
Here \(g_k\) is a power of two, so each preceding nonunit factor is even.
The largest factor is even as well, since the binary nullity is positive.
Thus the binary nullity of the reduced matrix counts all nonunit factors.
These values equal \(b(8,3)-1\) and \(b(8,4)-1\), proving minimality.
For the path, \(\ell_{2,3}(P_8)=49\) and \(\ell_{2,4}(P_8)=56\).
Equation~\eqref{eq:prime-rank} therefore gives \(\rho_3(P_8)\ge6\) and
\(\rho_4(P_8)\ge13\).

\section{Maximizers in odd order}\label{sec:odd}
Let \(n\) be odd. By complementation, every pair of levels \(k,n-k\)
has the same maximizers. Since Section~\ref{sec:framework} settles
\(h=1\), the remaining extremal comparisons reduce to \(2\le h\le(n-1)/2\).

Set \(\nu=\binom n{k-1}\), \(c=c_{n,k}\) and \(\lambda=k(n-k+1)\).
On \(X=V(K_n)\), put \(U=U_k(X)\), so \(U\) is \(N\times\nu\).
The diagonal of \(UU^\top\) is \(k\), and its off-diagonal entries
record adjacent configurations in the Johnson graph \(F_k(K_n)\). Thus
\begin{equation}\label{eq:john}
 L_k(K_n)=\lambda I_N-UU^\top .
\end{equation}
\begin{theorem}\label{thm:stable}
Let \(n\) be odd and \(2\le k\le(n-1)/2\). If the bound \(R(n,k)\) of
\eqref{eq:R} exceeds \(\binom n{k-1}\), then \(K_n\) is the unique
connected graph attaining \(M(n,k)\), up to isomorphism.
In particular, this holds for odd \(n\ge5k\).
\end{theorem}
\begin{proof}
For any prime \(q\mid\lambda\), \eqref{eq:john} gives
\(\ell_{q,k}(K_n)\le\nu\). By Proposition~\ref{prop:noncomplete},
every noncomplete \(G\) satisfies \(\ell_{p,k}(G)\ge R(n,k)\) for
every prime \(p\). When \(R(n,k)>\nu\), \eqref{eq:prime-rank} gives
\(\rho_k(G)<\rho_k(K_n)\). To verify the sufficient condition \(n\ge5k\),
write \(R(n,k)=c+\binom{n-4}{k-1}+\binom{n-4}{k-3}\) and use
\[
 \frac{\binom{n-4}{k-1}}{c}
   =\frac{(n-k-1)(n-k-2)}{(n-2)(n-3)}\ge\frac{16}{25},
 \qquad
 \frac{\nu}{c}=\frac{n(n-1)}{(n-k+1)(n-k)}\le\frac{25}{16}.
\]
Since \(1+16/25>25/16\), these inequalities give \(R(n,k)>\nu\).
\end{proof}

We also need the complementary estimate at primes \(p\nmid\lambda\).
If \(L_k(K_n)x=0\), then \(x=\lambda^{-1}UU^\top x\) lies in
\(\im U\). Hence \(\ell_{p,k}(K_n)\ge N-\nu\).

\subsection{An infinite family at the middle level}
The graph \(B_n\) has an involution exchanging its two universal
vertices. At certain primes the symmetric and antisymmetric parts
contribute equally to the token Laplacian kernel.

\begin{proposition}\label{max:book-rank}
Let \(2\le k\le n-2\), and let \(p\) be an odd prime such that
\(p\mid n\) and \(p\nmid k\). Then
\[
 \nullity_{\F_p}L_k(B_n)=2c_{n,k},\qquad
 r_{p,k}(B_n)=2c_{n,k}-1 .
\]
\end{proposition}

\begin{proof}
Write \(u,v\) for the universal vertices, \(X\) for the independent set
of size \(m=n-2\), and \(U_j=U_j(X)\).
Partition the configurations according to their intersection with
\(\{u,v\}\), which is \(\varnothing,\{u\},\{v\}\), or \(\{u,v\}\).
The corresponding subsets of \(X\) have sizes \(k,k-1,k-1,k-2\).
Since \(p\) is odd, the involution interchanging \(u\) and \(v\) splits
the configuration space into its symmetric and antisymmetric subspaces.
An antisymmetric vector has coordinates \((0,y,-y,0)\). Its Laplacian
image is \(n(0,y,-y,0)\), so all \(\binom m{k-1}\) dimensions lie in
the kernel. A symmetric vector has coordinates \((x,y,y,z)\).
In the coordinates \((x,y,z)\) the Laplacian is
\begin{equation}\label{max:block}
 \begin{pmatrix}
 2kI&-2U_k&0\\
 -U_k^\top&mI&-U_{k-1}\\
 0&-2U_{k-1}^\top&2(n-k)I
 \end{pmatrix}.
\end{equation}
Since \(n=0\) in \(\F_p\) and \(k\) is invertible, the first and
third kernel equations give \(x=k^{-1}U_k y\) and
\(z=-k^{-1}U_{k-1}^\top y\). Substitution into the middle equation gives
\[
 k^{-1}\bigl(U_{k-1}U_{k-1}^\top-U_k^\top U_k-2kI\bigr)y=0.
\]
The two Gram matrices have the same off-diagonal entries, and their
diagonal entries are \(k-1\) and \(m-k+1\), respectively. Their
difference is therefore \((2k-n)I\). The middle equation holds for
every \(y\), so the symmetric kernel also has dimension \(\binom m{k-1}\).
Adding the two dimensions and applying \eqref{eq:prime-rank} gives the result.
\end{proof}

\begin{theorem}\label{levels:infinite-theorem}
Let $s\ge5000$ satisfy $s\equiv5\pmod6$, and put $n=2s+1$.
Then
\[
 \rho_s(B_n)>\rho_s(K_n),\qquad
 \rho_{s+1}(B_n)>\rho_{s+1}(K_n).
\]
Thus every sufficiently large token number congruent to \(5\) or \(0\)
modulo six occurs at an odd order for which the complete graph fails
to maximize the generator number.
\end{theorem}

\begin{proof}
The Johnson graph \(J(n,s)=F_s(K_n)\) has Laplacian eigenvalues
\(\lambda_i=i(n-i+1)\) with multiplicities
\(\mu_i=\binom ni-\binom n{i-1}\) for \(0\le i\le s\)
\cite[Section~5]{DDF21}. After reduction modulo \(p\), the nullity
is at most the algebraic multiplicity of zero. This is the sum of
\(\mu_i\) over those \(i\) congruent to \(0\) or to \(n+1\) modulo \(p\),
with coincident classes counted once. Set \(N=\binom ns\) and
\(\mu_*=\max_i\mu_i\). The weights sum to \(N\) and are unimodal. Indeed, for \(0\le i<s\) and \(j=s-i\), the ratio of consecutive terms gives
\(\mu_{i+1}\ge\mu_i\) exactly when \(2j(j+1)\ge s+1\).

For \(0\le j\le s\) the largest weight can be bounded using
\begin{align*}
 \frac{\mu_{s-j}}{N}
 &=\frac{2(j+1)}{s+j+2}
   \prod_{a=0}^{j-1}\frac{s-a}{s+a+2}\\
 &\le\frac{2(j+1)}{s+2}
   \exp\!\left(-\frac{j(j+1)}{2s+1}\right).
\end{align*}
Here $\log(1-x)\le-x$ bounds each factor in the product.
For $j\ge1$, put $x=j+1$ and use $j(j+1)\ge x^2/2$.
Maximizing $x\exp(-x^2/(4s+2))$ over $x\ge0$ gives
\begin{equation}\label{levels:weight-bound}
 \frac{\mu_*}{N}\le\frac{2\sqrt{2s+1}}{\sqrt{\mathrm e}\,(s+2)}
 <\frac1{40}\qquad(s\ge5000).
\end{equation}
The term $j=0$ satisfies the same bound. For the final inequality,
one may use $\mathrm e>8/3$ and
$(s+2)^2>2400(2s+1)$ for $s\ge5000$.

For each integer \(1\le t\le\mu_*\), the indices with \(\mu_i\ge t\)
form an interval. Among \(d\) consecutive integers, at most \(d/q+1\)
belong to a given class modulo \(q\). Summing over \(t\), any single
class has total weight at most \(N/q+\mu_*\). Since \(3\mid n+1\), the
nullity at \(p=3\) is at most \(N/3+\mu_*\). At \(p\ge5\) it is at
most \(2N/5+2\mu_*\). Both bounds are less than \(N/2\).
At \(p=2\), \eqref{eq:binary-complete} gives nullity \(sN/(2s+1)<N/2\).
Thus \(\rho_s(K_n)<N/2-1\). Each prime \(p\mid n\) is odd and coprime
to \(s\). Proposition~\ref{max:book-rank} gives
\[
 r_{p,s}(B_n)=2\binom{2s-1}{s-1}-1
             =\frac{s+1}{2s+1}N-1>N/2-1 .
\]
Complementation gives the comparison at \(s+1\).
\end{proof}

\subsection{A reduction and the first middle levels}
For odd \(n\ge7\), let \(\mathcal C_n\) consist of the connected graphs
on \(n\) vertices with no two disjoint triples whose cross edges admit
a unique perfect matching. On \(n\) vertices define \(H_n\) as follows.
Label seven vertices by the nonzero vectors in \(\F_2^3\) and the
remaining \(n-7\) by \(e_1=(1,0,0)\). Join two distinct vertices
exactly when their labels have dot product one in \(\F_2\). Put
\[
 \theta(n,k)=\tfrac12\left\{\binom nk+[x^k](1+x^2)^3(1+x)^{n-6}\right\}-1.
\]
\begin{proposition}\label{prop:reduction}
For every odd \(n\ge7\) and \(1\le k<n\),
\[
 M(n,k)=\max\left\{\theta(n,k),\,\max_{G\in\mathcal C_n}\rho_k(G)\right\}.
\]
\end{proposition}
\begin{proof}
For \(G\notin\mathcal C_n\), Lemma~\ref{lem:matching} with three
matched pairs gives \(\rho_k(G)\le\theta(n,k)\). To obtain the opposite
inequality for \(M(n,k)\), consider \(H_n\). The vertices labelled
by the three unit vectors are connected through their pairwise sums.
Every other vertex is adjacent to one of these vertices or sums.
Let \(Z\) be the \(n\times3\) matrix with the vertex labels as rows.
Each coordinate occurs four times among the seven distinct labels,
each pair of coordinates occurs twice, and \(n-7\) is even.
Hence \(Z^\top\one=0\) and \(Z^\top Z=0\). The off-diagonal entries
and row sums give \(L(H_n)=ZZ^\top\) over \(\F_2\). This matrix has
rank three because \(Z\) is injective and \(Z^\top\) is surjective.
Its square is zero, so its Jordan form has three blocks of size two
and \(n-6\) blocks of size one.

In the exterior action, fix the occupancies of the three Jordan pairs
and all choices outside them. If at least one pair is singly occupied,
the block has rank half its dimension by the characteristic-two argument
in Lemma~\ref{lem:matching}. All other basis wedges lie in the kernel.
Counting these wedges and using \eqref{eq:prime-rank} gives
\(r_{2,k}(H_n)=\theta(n,k)\). Thus \(M(n,k)\ge\theta(n,k)\), as required.
\end{proof}

\begin{theorem}[Odd-order maxima]\label{thm:odd}
For odd \(n\) and \(k\in\{3,4\}\) with \(2k\le n\), the table gives
\(M(n,k)\) and every maximizing graph. An indicator \(\mathbf1_{\{E\}}\)
equals one if the condition \(E\) holds and zero otherwise.
\[
\begin{array}{@{}ccll@{}}
\toprule
 k & n & M(n,k) & \text{all maximizing graphs}\\ \midrule
 3 & 7 &19 & B_7\\
 3 & n\ge9\text{ odd} &\binom n3-\binom n2+\mathbf1_{\{3\mid\binom n2\}} & K_n\\
 4 & 9 &69 & K_9,\ B_9\\
 4 & n\ge11\text{ odd} &\binom{n-1}{4}-1 & K_n\\
\bottomrule
\end{array}
\]

At the next middle level \(M(11,5)=M(11,6)=253\), attained by \(H_{11}\).
\end{theorem}
\begin{proof}

Use \(U=U_k(V(K_n))\) and \(\nu=\binom n{k-1}\) as in \eqref{eq:john}.
Wilson's integral diagonal form for \(U\) has entry \(k-i\) with
multiplicity \(\binom ni-\binom n{i-1}\) for \(0\le i<k\)
\cite{Wilson90,Sin}.

For \(k=3\) and odd \(n\ge9\), \(N\ge2\nu\). At \(p\nmid3(n-2)\),
the rank of \(L_3(K_n)\) is at least \(N-\nu\ge\nu\).
For \(p>3\) dividing \(n-2\), \(U\) is injective and \(U^\top\)
surjective, giving rank \(\nu\) in \eqref{eq:john}. At \(p=3\),
Wilson's form shows that \(\ker U\) has dimension one. Each row of
\(U\) sums to three, so \(\ker U=\langle\one\rangle\) and
\(\im U^\top=\one^\perp\). Hence
\[
 \rank_{\F_3}(UU^\top)=\nu-1-
 \dim(\langle\one\rangle\cap\one^\perp)=\nu-1-\mathbf1_{\{3\mid\nu\}}.
\]
This is the minimum rank over all primes. For odd \(n\ge11\),
\(R(n,3)-\nu=(n^2-13n+28)/2>0\), giving uniqueness by
Theorem~\ref{thm:stable}.

For \(k=4\) and odd \(n\ge11\), again \(N\ge2\nu\).
By \eqref{eq:binary-complete}, the binary rank is
\(q=\binom{n-1}{3}=\nu-\binom{n-1}{2}\).
At \(p\nmid4(n-3)\) the rank is at least \(\nu\). At any \(p\ge5\)
dividing \(n-3\), Wilson's form gives full column rank for \(U\),
so \(UU^\top\) has rank \(\nu\). If \(3\mid n-3\), then
\(\rank_{\F_3}U=\nu-(n-1)\). Consequently
\(\rank_{\F_3}(UU^\top)\ge2\rank_{\F_3}U-\nu=\nu-2(n-1)>q\).
The minimum rank is therefore \(q\). With \(m=n-4\ge7\),
\[
 R(n,4)-q=\binom m3+m-\binom{m+2}{2}>0 .
\]
The right-hand side is six at \(m=7\) and increases thereafter.
This proves the last row of the table.

It remains to verify the small orders. At order seven enumerate the
853 connected graphs \cite{McKay}. At orders nine and eleven it
suffices by Proposition~\ref{prop:reduction} to enumerate
\(\mathcal C_n\). In the vertex extension used for
Theorem~\ref{thm:extrema}, a pair of triples with a unique
cross-matching persists under every extension. Thus the search can
discard its graph immediately. The class counts for orders five
through eleven are \(21,37,63,103,159,244,365\).

For \((n,k)=(7,3),(9,3),(9,4)\), use the respective rank thresholds
\(t=16,35,57\). Outside \(\mathcal C_9\), Lemma~\ref{lem:matching}
already gives rank at least \(37\) for \(k=3\) and \(57\) for \(k=4\).
If \(\ell_{p,k}(G)<t\), then \(p\) divides every nonzero determinant
of a \(t\times t\) submatrix of \(L_k(G)\). Take the gcd of a
collection of these determinants and test its prime divisors by
modular row reduction. The triples with \(\ell_{p,k}(G)<t\) are
\[
\begin{array}{c|l}
(n,k)&(G,p,\ell_{p,k}(G))\\ \hline
(7,3)&(B_7,7,15)\\
(9,3)&(K_9,3,34)\\
(9,4)&(K_9,2,56),\ (B_9,3,56).
\end{array}
\]

At \((n,k)=(11,5)\) the coefficient of \(x^5\) in
\((1+x^2)^3(1+x)^5\) is \(46\). Hence \(\theta(11,5)=253\).
Proposition~\ref{prop:reduction} reduces the upper bound to
rank at least \(208\) on \(\mathcal C_{11}\).

Since \(N=\binom{11}{5}=462\), a rank below \(208\) at \(p\) would give
\(r_{p,5}(G)\ge254\), so \(p^{254}\mid \tau(F_5(G))\). Each configuration
has degree at most \(5(11-5)=30\). Hadamard's inequality for the
positive definite reduced Laplacian gives \(\tau(F_5(G))\le30^{461}<512^{254}\).
Thus it suffices to check primes below \(512\). For each of the 365
survivors, eliminate integral unit pivots. If there are \(r<208\)
such pivots, take a nonsingular minor of order \(208-r\) in the residual
by pivoting modulo \(65521\). Evaluate its determinant over \(\Z\) and
test the residual at each prime below \(512\) dividing that determinant.
All 365 graphs satisfy the rank bound at every prime. Since
\(r_{2,5}(H_{11})=253\), this proves \(M(11,5)=253\).

\end{proof}

\section{The maximum over trees}\label{sec:tree-extrema}
By complementation, \(\rho_k(T)=\rho_h(T)\) for every tree \(T\).
In this section \(N=\binom nh\). To show that a competing tree \(T\)
requires fewer generators than \(S_n\), it suffices to find one prime
\(q\) for which
\[
 \ell_{p,h}(T)>\ell_{q,h}(S_n)\quad\text{for every prime }p.
\]
Indeed, \eqref{eq:prime-rank} then gives \(\rho_k(T)<\rho_k(S_n)\).
We obtain the right-hand rank from inclusion matrices and bound the
left-hand ranks using paths in \(T\).

\subsection{The Laplacian of the star}
Let \(X\) be the \(n-1\) leaves of \(S_n\). There are
\(N_0=\binom{n-1}{h}\) configurations avoiding the center and
\(N_1=\binom{n-1}{h-1}\) containing it, with \(N_0+N_1=N\).
A move across these two classes adds or deletes one leaf.
This incidence description also gives the Laplacian spectrum and the
spanning-tree count \cite[Proposition~3.9 and Corollary~3.10]{AHT26}.
For \(2\le h\le n/2\), put \(U=U_h(X)\). Ordering the two classes as above gives
\begin{equation}\label{eq:tree-star-block}
 L_h(S_n)=\begin{pmatrix}hI_{N_0}&-U\\-U^\top&(n-h)I_{N_1}\end{pmatrix}.
\end{equation}
At \(p\nmid h\), the first diagonal block gives
\(\ell_{p,h}(S_n)\ge N_0\). At \(p\mid h\), the top block row and the
bottom block row each have rank at most \(N_1\), so
\(\ell_{p,h}(S_n)\le2N_1\). More precisely, over \(\F_p\) put
\(E=\ker U\) and let \(\gamma(y,z)=(n-h)y^\top z\) for \(y,z\in E\).
Then
\[
 \ell_{p,h}(S_n)=2\rank_{\F_p}U+\rank_{\F_p}\gamma .
\]
Indeed, a kernel vector \((x,y)\) satisfies \(y\in E\) and
\(U^\top x=(n-h)y\). The latter equation is solvable exactly when
\(y\) belongs to the radical of \(\gamma\), since \(\im U^\top=E^\perp\).
For each such \(y\), the solutions for \(x\) form a translate of
\(\ker U^\top\). Counting dimensions gives the formula.
Wilson's diagonal form \cite{Wilson90} gives
\[
 \dim_{\F_p}E=\sum_{\substack{0\le i<h\\p\mid h-i}}
       \left(\binom{n-1}i-\binom{n-1}{i-1}\right).
\]
If \(h=p\), only \(i=0\) contributes. Since \(U\one=h\one=0\) in
\(\F_p\), we have \(E=\langle\one\rangle\). The form vanishes on this
line because \((n-h)N_1=hN_0\). Thus \(\ell_{p,h}(S_n)=2(N_1-1)\) at \(p=h\).
At any other prime the rank is at least \(N_0\). When \(n\ge3h\),
\(N_0/N_1=(n-h)/h\ge2\), so the minimum rank occurs at \(p=h\).

\begin{corollary}[Prime effective levels]\label{cor:prime-tree}
Suppose \(h\) is prime and \(n\ge3h\). Then
\[
 \rho_k(S_n)=\binom nh-2\binom{n-1}{h-1}+1 .
\]
If also \(h\le10\) or \(6n\ge25h-7\), this equals \(M_{\rm tree}(n,k)\).

For \(k=5\), the star maximizes \(\rho_5\) among trees at every order
\(n\ge6\). For \(n\ge14\) the value of this maximum is
\(\binom n5-2\binom{n-1}{4}+1\).
\end{corollary}
\begin{proof}
The prime-level formula follows from \eqref{eq:prime-rank} and the
preceding calculation at \(p=h\). For \(k=5\), the effective level is
at most five, so Theorem~\ref{thm:tree} applies even when \(n<10\).
For \(n\ge15\) we have \(h=5\) and \(n\ge3h\). The value at \(n=14\)
is obtained in the finite comparison at the end of this section.
\end{proof}

\begin{lemma}[Laplacian rank of the star over \(\F_2\)]\label{lem:tree-binary}
For \(2\le h\le n/2\), the ranks \(\ell_{2,h}(S_n)\) are
\[
\begin{array}{c|cc}\toprule
 &n\ {\rm even}&n\ {\rm odd}\\\midrule
 h\ {\rm even}&2\binom{n-2}{h-1}&\binom{n-1}{h-1}+\binom{n-3}{h-1}\\[2pt]
 h\ {\rm odd}&N-\binom{n-2}{h-1}&\binom{n-1}h+\binom{n-3}{h-2}\\\bottomrule
\end{array}
\]
\end{lemma}
\begin{proof}
Use the additive action \(\mathcal D_h\) from \eqref{eq:token-exterior}.
For even \(n\), \(L(S_n)\) acts as the identity on the subspace of
leaf vectors of coordinate sum zero. The center vector and the sum
of the leaf vectors span a complementary two-dimensional nilpotent
Jordan block. Decompose the exterior power according to whether a
wedge takes zero, one, or two factors from this block. For even \(h\)
the one-factor summand is invertible and both other summands are
killed. For odd \(h\) only the one-factor summand contributes to
the kernel, with nullity \(\binom{n-2}{h-1}\).

For odd \(n\), the all-one vector spans a zero summand. On its
orthogonal complement \(L(S_n)=I+Q\), where \(Q\) sends a vector
to its center coordinate times the sum of the leaf vectors. Thus \(Q\)
has a single nilpotent block of size two and all other blocks are zero.
As in Proposition~\ref{prop:binary-complete}, \(\mathcal D_j(Q)\)
has rank \(\binom{n-3}{j-1}\) and square zero. Hence
\(\mathcal D_j(I+Q)=jI+\mathcal D_j(Q)\) is invertible for odd \(j\).
Use \(j=h\) for wedges omitting the all-one vector and \(j=h-1\)
for wedges containing it. Adding the two ranks gives the last column.
\end{proof}

\subsection{Paths in a competing tree}

\begin{lemma}\label{lem:tree-path}
Let \(T\) be a tree on \(n\) vertices containing a path on
\(s\in\{4,5,7\}\) vertices. For every prime \(p\),
\[
 \ell_{p,h}(T)\ge \Phi_s(n,h):=\sum_{j=0}^s u_{s,j}\binom{n-s}{h-j},
 \qquad
 \begin{array}{c|l}
 s&(u_{s,0},\ldots,u_{s,s})\\ \hline
 4&(0,3,4,3,0)\\
 5&(0,4,8,8,4,0)\\
 7&(0,6,18,28,28,18,6,0).
 \end{array}
\]

\end{lemma}
\begin{proof}
Give the path vertices successive weights \(0,\ldots,s-1\).
Deleting the path edges leaves one path vertex in each component.
Give its weight to the whole component. For a configuration \(X\),
write \(w(X)\) for its total weight and let \(Q\) be diagonal with \(Q_{XX}=t^{w(X)}\).
The entries of \(tQ^{-1}L_h(T)Q\) are polynomials. At zero the only
surviving entries represent moves forward along the path and have
coefficient \(-1\). A square minor nonzero after specialization was
already nonzero over \(\F_p(t)\), where the conjugation and scaling
preserve rank.

Fix the configuration off the path, leaving \(j\) tokens on it.
The sum of the positions of these tokens grades the configurations.
The directed operator maps each grade to the next. For two tokens on
four vertices the grades have sizes \(1,1,2,1,1\), and each consecutive
block has a unit entry. On five vertices the sizes are \(1,1,2,2,2,1,1\).
Both central square blocks are unimodular, giving rank eight. With a single
token the rank is \(s-1\). Reversing the path and taking complements
interchanges \(j\) and \(s-j\). For the seven-vertex row, grade the
\(j\)-subsets \(I\subseteq\{0,\ldots,6\}\) by \(g=\sum_{i\in I}i\).
The block from grade \(g\) to grade \(g+1\) has, up to sign, a one
in column \(I\) and row \((I\setminus\{i\})\cup\{i+1\}\) for each
\(i\in I\) with \(i<6\) and \(i+1\notin I\). Integer row and column
operations give at least \(6,18,28\) unit diagonal entries in total
over the grades for \(j=1,2,3\), respectively. The routine
\texttt{path\_bounds} in the source package reproduces these reductions.
There are \(\binom{n-s}{h-j}\) choices off the path, yielding \(\Phi_s(n,h)\).
\end{proof}

\begin{proof}[Proof of Theorem~\ref{thm:tree}]
At \(h=1\), \(F_k(T)\cong T\) and \(K(T)\) is trivial. Assume \(h\ge2\).

\emph{Even effective levels.}
Every tree other than the star contains \(P_4\). Write
\(x_j=\binom{n-4}{h-j}\) for \(1\le j\le4\), so
\(\Phi_4(n,h)=3x_1+4x_2+3x_3\). For even \(h\),
Lemma~\ref{lem:tree-binary} and Pascal's identity give
\[
 \Phi_4(n,h)-\ell_{2,h}(S_n)=
 \begin{cases}x_1+x_3,&n\text{ even},\\x_1-x_4,&n\text{ odd}.\end{cases}
\]
For odd \(n\ge2h+1\), binomial symmetry and unimodality give \(x_1>x_4\).
For even \(n\), \(x_1+x_3>0\) except at \((n,h)=(4,2)\).
Lemma~\ref{lem:tree-path} now gives strictness at every other pair.
At \((4,2)\), the order-four calculation of Section~\ref{sec:rigidity}
gives \(\rho_2(S_4)=\rho_2(P_4)=1\).

\emph{Orders satisfying \(6n\ge25h-7\).}
For any \(h\ge2\) one has
\(\Phi_4(n,h)-2N_1=x_1-2x_2-3x_3-2x_4\).
Under the stated condition, \(x_1>0\) and
\(x_2/x_1=(h-1)/(n-h-2)\le6/19\).
Subsequent ratios of consecutive positive \(x_j\) are smaller.
With \(q=6/19\), the inequality
\(2q+3q^2+2q^3=6816/6859<1\) gives \(\Phi_4(n,h)>2N_1\).
At any prime divisor of \(h\), the star has Laplacian rank at most
\(2N_1\) by \eqref{eq:tree-star-block}. Each competing tree has
rank at least \(\Phi_4(n,h)\) at every prime, proving uniqueness.

\emph{Trees of diameter at least six.} Let \(h\ge5\) be odd and \(y_j=\binom{n-7}{h-j}\).
By Lemma~\ref{lem:tree-binary}, \(\ell_{2,h}(S_n)\le N-\binom{n-2}{h-1}\).
Expanding the seven-vertex bound gives
\begin{align*}
 \Phi_7(n,h)-\left(N-\binom{n-2}{h-1}\right)
  &=-y_0+2y_2+3y_3+3y_4+2y_5-y_7,\\
 \Phi_7(n,h)-2N_1&=4y_1+6y_2-2y_3-12y_4-12y_5-6y_6-2y_7.
\end{align*}
Here \(y_2>0\) and \(y_7\le y_5\). If \(n\le14h/5\), then
\[
 \frac{y_0}{y_2}=\frac{(n-h-6)(n-h-5)}{h(h-1)}\le(9/5)^2,\qquad
 \frac{y_3}{y_2}=\frac{h-2}{n-h-4}\ge5/9 .
\]
The first difference is positive since \(2+3(5/9)>(9/5)^2\).
If \(n\ge14h/5\), then \(y_1\ge y_2\) and all successive ratios from
\(y_2\) onward are at most \(q=3/5\) until the coefficients vanish.
Now \(2q+12q^2+12q^3+6q^4+2q^5=28266/3125<10\), so the second difference
is positive. In both ranges any tree containing \(P_7\) has strictly
smaller \(\rho_k\) than the star.

\emph{Small odd effective levels.}
It remains to establish the asserted maxima and ties for
\(h=3,5,7,9\) below the linear threshold. For \(h=3\) this leaves
\(6\le n\le11\). Generate all trees by adjoining leaves and identifying
isomorphic results. Compare their token Laplacians over the primes
allowed by \eqref{eq:tree-cutoff} below. The maxima, in increasing order
of \(n\), are \(5,10,15,29,49,76\). The sole additional maximizer is
\(D_{2,2}\) at \(n=6\).

For \(h=5,7,9\), take \(n_0=19,27,35\), respectively. The pairs
with \(n\ge n_0\) and \(6n<25h-7\) are
\((n,h)=(19,5),(27,7),(35,9),(36,9)\).
Let \(u=2(N_1-1)\) for \(h=5,7\) and \(u=2N_1\) for \(h=9\).
At a prime dividing \(h\), the star has Laplacian rank at most \(u\)
by \eqref{eq:tree-star-block} and the prime-level calculation following it.
For the four pairs, \(\Phi_4(n,h)-u\) is respectively
\(112,3544,80910,665260\). The star therefore uniquely maximizes
\(\rho_k\) at each pair.
There remain \(9+13+17=39\) pairs with \(2h\le n<n_0\).
For a fixed pair, let \(w>0\) be a known integer lower bound for
\(\rho_h(S_n)\). A competing tree can match it at \(p\) only if
\(r_{p,h}(T)\ge w\). Every base edge allows
\(\binom{n-2}{h-1}\) token moves counted as undirected edges, so
\(F_h(T)\) has \(e=(n-1)\binom{n-2}{h-1}\) edges. Any prime with
\(r_{p,h}(T)\ge w\) must satisfy
\begin{equation}\label{eq:tree-cutoff}
 p^w\le\tau(F_h(T))\le \frac1N\left(\frac{2e}{N-1}\right)^{N-1}.
\end{equation}
For the first inequality, \(p\) divides at least \(w\) Smith factors.
For the second, the \(N-1\) positive Laplacian eigenvalues sum to \(2e\)
and have product \(N\tau(F_h(T))\).

At each pair take \(w\) from the largest certified lower bound on
\(r_{p,h}(S_n)\) at \(p=2\) or \(p\mid h\). At all 39 pairs the
integer comparison gives \(\Phi_5(n,h)>N-1-w\). Hence any tree
containing \(P_5\) has \(\rho_h(T)<w\) by Lemma~\ref{lem:tree-path}.
The remaining nonstar trees have diameter three, so each is a double
star \(D_{a,b}\). We test \(1\le b\le a\) with \(a+b=n-2\) at
all primes allowed by \eqref{eq:tree-cutoff}.
For an odd prime \(p\), represent the vacant and occupied states of
one leaf by a basis \(X,Y\) of \(V=\F_p^2\). The tensor space
\(V^{\otimes a}\) of the \(a\) leaves at one center has a filtration
whose graded factors are \(\operatorname{Sym}^{a-2i}V[i]\) for
\(0\le i\le\lfloor a/2\rfloor\), with multiplicities
\(\binom ai-\binom a{i-1}\). Here \([i]\) shifts occupancy by \(i\).
For the inductive step, the multiplication map
\(\operatorname{Sym}^rV\otimes V\to\operatorname{Sym}^{r+1}V\) is
onto. For \(r\ge1\) its kernel is the image of
\(f\mapsto Xf\otimes Y-Yf\otimes X\) on \(\operatorname{Sym}^{r-1}V[1]\).
Both maps commute with the raising and lowering operators
\(Y\partial_X\) and \(X\partial_Y\).
At occupancy \(s\) the respective coefficients on the factor are
\(a-i-s,s-i\). A center--leaf move uses these coefficients with a
minus sign. The diagonal is the number of legal moves, and a move
between the centers has entry \(-1\). The resulting block triangular
matrix has rank at least the sum of its diagonal-block ranks. This
gives an upper bound on \(r_{p,h}(D_{a,b})\). Allowing \(b=0\) in
the same computation represents \(S_n\), with the second endpoint
of the central edge now a leaf.

In characteristic two split each nonempty leaf class into odd-sized
parts (at most two). The sum-zero subspace in each part is an identity
summand of the base Laplacian. The part indicators and the centers
span a complementary invariant space of dimension at most six.
Equation~\eqref{eq:token-exterior} then gives the exact
\(\ell_{2,h}(D_{a,b})\) and hence \(r_{2,h}(D_{a,b})\).
At \(h=9\) we also compute \(r_{3,9}(S_n)\) exactly.
With \(V=\F_3^2\), set \(M_j=\operatorname{Sym}^2V\otimes
V^{\otimes j}\). The supplied \(24\)-dimensional change of basis
verifies the graded isomorphism \(M_3\cong M_0\oplus M_0[3]\oplus
M_1[1]^{\oplus3}\), commuting with both operators. Tensoring this
identity with further copies of \(V\) and using
\(V^{\otimes2}\cong M_0\oplus\F_3[1]\) gives exact ranks in each grade.
The executable verification checks the change of basis and uses exact
integer and finite-field arithmetic. At every one of the 39 pairs the
upper and lower bounds for the star agree. No double star exceeds
the star, and the ties listed in the theorem are attained at \(p=2\).
In particular the five-token calculation at \(n=14\) gives
\(\rho_5(S_{14})=573=\binom{14}{5}-2\binom{13}{4}+1\).
This also proves the stated extension of Corollary~\ref{cor:prime-tree}.
\end{proof}

\paragraph{Remaining questions.}
Does \(\rho_k(S_n)=M_{\rm tree}(n,k)\) hold for every \(n\ge2\) and
\(1\le k<n\)? Theorem~\ref{thm:tree} reduces the question to odd
\(h\ge11\) and \(2h\le n<(25h-7)/6\). Any tree \(T\) with
\(\rho_k(T)>\rho_k(S_n)\) in this range must have diameter three,
four or five.

For connected base graphs of odd order, it remains to determine
\(M(n,k)\) at the unresolved middle levels. At the other extreme,
even for \(k=2\) a characterization of all \(G\) with
\(\rho_2(G)=m(n,2)\) is open. More generally, which base graphs
attain the lower bound in \eqref{eq:general-upper}?


\section*{Declaration on the use of generative AI}
ChatGPT was used to assist in investigating extremal cases, checking mathematical results, simplifying proofs, and editing the exposition. The authors take full responsibility for the content and mathematical correctness of the manuscript.


\begin{thebibliography}{99}

\bibitem{AHT26} E.~Acosta Troncoso, C.~Hern\'andez-Cruz, and A.~Trujillo-Negrete,
Token graphs of stars, preprint (2026).
\arxiv{2611.11191}.

\bibitem{BHN97} R.~Bacher, P.~de la Harpe, and T.~Nagnibeda,
The lattice of integral flows and the lattice of integral cuts on a finite graph,
\emph{Bulletin de la Soci\'et\'e Math\'ematique de France}
\textbf{125} (1997), no.~2, 167--198.
\doi{10.24033/bsmf.2303}.

\bibitem{BMMPR12} A.~Berget, A.~Manion, M.~Maxwell, A.~Potechin, and V.~Reiner,
The critical group of a line graph,
\emph{Annals of Combinatorics}
\textbf{16} (2012), no.~3, 449--488.
\doi{10.1007/s00026-012-0141-x}.

\bibitem{Big99} N.~L.~Biggs,
Chip-firing and the critical group of a graph,
\emph{Journal of Algebraic Combinatorics}
\textbf{9} (1999), 25--45.
\doi{10.1023/A:1018611014097}.

\bibitem{CP18} S. Corry, D.~Perkinson, \emph{Divisors and Sandpiles: An Introduction to Chip-Firing}, American Mathematical Society, 2018.

\bibitem{DDF21} C.~Dalf\'o, F.~Duque, R.~Fabila-Monroy, M.~A.~Fiol, C.~Huemer,
A.~L.~Trujillo-Negrete, and F.~J.~Zaragoza Mart\'inez,
On the Laplacian spectra of token graphs,
\emph{Linear Algebra and its Applications}
\textbf{625} (2021), 322--348.
\doi{10.1016/j.laa.2021.05.005}.

\bibitem{DF24} C. Dalf\'o, M. A. Fiol, On the algebraic connectivity of some token graphs, \emph{J. Algebraic Combin.} \textbf{60} (2024), 45--56.

\bibitem{DFM25} C.~Dalf\'o, M.~A.~Fiol, and A.~Messegu\'e,
Some bounds on the Laplacian eigenvalues of token graphs,
\emph{Discrete Mathematics} \textbf{348} (2025), no.~4, article~114382.
\doi{10.1016/j.disc.2024.114382}.

\bibitem{Ducey2025} J.~E.~Ducey, L.~Engelthaler, J.~Gathje, B.~Jones, I.~Pfaff, and J.~Plute,
Integer diagonal forms for subset intersection relations,
\emph{Algebraic Combinatorics}
\textbf{8} (2025), no.~1, 29--57.
\doi{10.5802/alco.406}.

\bibitem{FFHHUW12} R.~Fabila-Monroy, D.~Flores-Pe\~naloza, C.~Huemer, F.~Hurtado,
J.~Urrutia, and D.~R.~Wood,
Token graphs,
\emph{Graphs and Combinatorics}
\textbf{28} (2012), no.~3, 365--380.
\doi{10.1007/s00373-011-1055-9}.

\bibitem{Lew24} A.~Lew, Garland's method for token graphs,
\emph{Linear Algebra and its Applications} \textbf{700} (2024), 50--60.
\doi{10.1016/j.laa.2024.07.018}.

\bibitem{McKay} B.~D.~McKay, Combinatorial Data: Graphs.
\href{https://users.cecs.anu.edu.au/~bdm/data/graphs.html}{Catalogue of simple graphs}.

\bibitem{Reyes2026} M.~A.~Reyes, C.~Dalf\'o, and M.~A.~Fiol,
On two algebras of token graphs,
\emph{Bolet\'in de la Sociedad Matem\'atica Mexicana}
\textbf{32} (2026), article~106.\newline
\doi{10.1007/s40590-026-00937-7}.

\bibitem{Sin} P.~Sin, Smith normal forms of incidence matrices,
\emph{Science China Mathematics} \textbf{56} (2013), 1359--1371.
\arxiv{1401.8210}.

\bibitem{SDFZ25} X.~Song, C.~Dalf\'o, M.~A.~Fiol, and S.~Zhang,
On the algebraic connectivity of token graphs and graphs under perturbations,
\emph{Discrete Applied Mathematics} \textbf{377} (2025), 134--146.
\doi{10.1016/j.dam.2025.06.057}.

\bibitem{Wilson90} R.~M.~Wilson,
A diagonal form for the incidence matrices of \(t\)-subsets vs.\ \(k\)-subsets,
\emph{European Journal of Combinatorics} \textbf{11} (1990), 609--615.\newline
\doi{10.1016/S0195-6698(13)80046-7}.
\end{thebibliography}
\end{document}